\documentclass{amsart}
\usepackage[T1]{fontenc}
\usepackage{lmodern,amssymb,mathtools,microtype}
\usepackage{fullpage}
\usepackage{tikz}
\usetikzlibrary{arrows.meta}
\usepackage{hyperref}
\newtheorem{theorem}{Theorem}[section]
\newtheorem{lemma}[theorem]{Lemma}
\theoremstyle{remark}
\newtheorem{remark}[theorem]{Remark}
\numberwithin{equation}{section}
\newcommand{\Capa}{\mathcal C}
\newcommand{\xx}{\mathbf{x}}
\newcommand{\yy}{\mathbf{y}}
\newcommand{\ttup}{\mathbf{t}}
\newcommand{\dd}{\,\mathrm{d}}
\newcommand{\es}{E_\varepsilon(f)}
\newcommand{\R}{\mathbb R}
\newcommand{\dx}{\partial_x}
\newcommand{\dy}{\partial_y}
\newcommand{\one}{\mathbf{1}}
\newcommand{\Ann}{\operatorname{Ann}}

\begin{document}

\title[Cartesian grids and planar sublevel sets]{Cartesian grids and planar sublevel sets for mixed derivatives}

\author{Yuda Chen}
\email{(Yuda Chen)math.yuda.chen@gmail.com}
\address{School of Mathematical Sciences and LPMC, Nankai University, Tianjin 300071, China}

\author{Olivine Silier}
\email{(Olivine Silier)olivine\_silier@berkeley.edu}
\address{Department of Mathematics, Evans hall, University of California, Berkeley, Berkeley CA, U.S.}

\author{Ruixiang Zhang}
\email{(Ruixiang Zhang)ruixiang@berkeley.edu, rzhang@ias.edu}
\address{Department of Mathematics, Evans hall, University of California, Berkeley, Berkeley CA, U.S.}
\curraddr{School of Mathematics, 1 Einstein Drive, Institute for Advanced Study, Princeton NJ, U.S.}

\date{}

\begin{abstract}
We prove uniform bounds for the area of $\{|f|\le\varepsilon\}$ in the unit square when one of $\dx^2\dy^2 f$, $\dx^2\dy^3 f$ or $\dx^3\dy^3 f$ is bounded below by one. The respective powers of $\varepsilon$ are $1/4$, $1/5$ and $1/6$, with logarithmic losses. All three exponents are optimal. The proofs of the upper bounds use the derivative hypotheses only through a bound on products of node separations for Cartesian grids contained in the sublevel set. 
\end{abstract}
\maketitle

\section{Introduction}

If $g^{(m)}\ge1$ on an interval, the set where $|g|\le\varepsilon$ has length $O_m(\varepsilon^{1/m})$. In two variables, a lower bound on $\dx^k\dy^\ell f$ with $k,\ell\ge1$ permits $f$ to vanish along an entire horizontal or vertical line. Can one still recover the power $1/(k+\ell)$ for the area of the sublevel set?

Write $I=[0,1]$, $Q=I^2$ and
\[
 \es=\{(x,y)\in Q: |f(x,y)|\le\varepsilon\}, \qquad L_t=\log(e/t)\quad (0<t\le1).
\]
We use Lebesgue measure throughout. The implicit constants in $\lesssim$, $\gtrsim$ and $\asymp$ depend only on the orders of differentiation. We recover this power up to logarithmic factors in the following cases.

\begin{theorem}\label{thm:main}
Let $0<\varepsilon\le 1/2$. In each line below, let $f$ be a real function on $Q$ of class $C^m$, where $m$ is the total order of the indicated derivative. Each hypothesis on the left, imposed throughout $Q$, implies the corresponding bound on the right.
\begin{equation}\label{eq:main}
\begin{aligned}
 \dx^2\dy^2 f\ge1 &\quad\Longrightarrow\quad |\es|\lesssim \varepsilon^{1/4} L_\varepsilon^2,\\
 \dx^2\dy^3 f\ge1 &\quad\Longrightarrow\quad |\es|\lesssim \varepsilon^{1/5} L_\varepsilon^{4/5},\\
 \dx^3\dy^3 f\ge1 &\quad\Longrightarrow\quad |\es|\lesssim \varepsilon^{1/6} L_\varepsilon^2.
\end{aligned}
\end{equation}
Interchanging the variables gives the same second bound under $\dx^3\dy^2 f\ge1$. The powers of $\varepsilon$ in \eqref{eq:main} are optimal.
\end{theorem}

For the last assertion, set $m=k+\ell$ and take
\[
 f(x,y)=\frac{(x+y-1)^m}{m!}.
\]
Then $\dx^k\dy^\ell f=1$. For $r=(m!\varepsilon)^{1/m}\le1$, the strip $|x+y-1|\le r$ has area $1-(1-r)^2=2r-r^2$ in $Q$. This proves sharpness of the powers of $\varepsilon$ alone.

\subsection{Previous work}
The one-dimensional estimate above is the sublevel set analogue of van der Corput's lemma (see \cite[Lemmas~1.1 and~1.2]{CCW}). It follows by interpolating at separated points of the sublevel set. Rogers \cite[Lemma~1]{Rogers} determined the sharp constant by optimizing the nodes of the divided difference. For the interpolation identities see de Boor \cite{deBoor}.

Carbery, Christ and Wright \cite[Corollary~3.10]{CCW} proved that $\dx^k\dy^\ell f\ge1$ with $2\le k\le\ell$ implies $|\es|\lesssim\varepsilon^{1/[k(\ell+1)]}$. This gives the exponents $1/6$, $1/8$ and $1/12$ in the order of \eqref{eq:main}. Our improvement concerns the scalar estimate. The operator bounds in \cite[Theorem~3.9]{CCW} involve a different choice of Lebesgue exponents. Carbery and Wright \cite[Theorem~2(c)]{CW} extended those bounds to domains with interval sections in both coordinate directions.

With the additional assumption that a pure derivative $\dx^N f$ for some $N>k$, or $\dy^N f$ for some $N>\ell$, has constant sign, \cite[Corollary~3.14]{CCW} gives the power $1/(k+\ell)$ without a logarithm. For polynomials of bounded degree the corresponding estimate holds in every dimension \cite[Theorem~7.1]{CCW}. Related distributional inequalities on convex bodies were proved in \cite{CWpoly}. Phong, Stein and Sturm \cite{PSS} studied multilinear level set operators in terms of Newton polyhedra. Gressman \cite{Gressman} developed a geometric approach using nonlinear differential operators built from Jacobians, with uniform bounds for data of bounded Pfaffian format. Here the constants are independent of upper bounds on derivatives and of the number of components of any section.

\subsection{The geometric problem}
If $\dx\dy f\ge1$ and the four vertices of an axis-parallel rectangle belong to $\es$, its area is at most $4\varepsilon$. This observation led Carbery, Christ and Wright \cite[Problem~6.1]{CCW} to ask whether every measurable set of area $p$ in $Q$ contains the vertices of such a rectangle of area $\gtrsim p^2$. They proved a lower bound of order $p^2/L_p$ \cite[Proposition~6.1]{CCW}. Keleti \cite[\S3]{Keleti} gave a quantitative estimate relating the two areas. Katz \cite{Katz} obtained the scale $p^2$ if one also allows axis-parallel hexagons, possibly self-crossing, with unsigned area. Katz, Krop and Maggioni \cite{KKM} studied the corresponding discrete box problem in three dimensions. The preprint \cite[Theorem~1]{Kovac} gives a negative answer to the rectangle question. We record its implication for higher orders in Remark~\ref{rem:loss}.

We use the hypothesis $\dx^k\dy^\ell f\ge1$ only to establish the following \emph{grid axiom} by divided differences. Every Cartesian grid in $\es$ with coordinate tuples $\xx=(x_0,\ldots,x_k)$ and $\yy=(y_0,\ldots,y_\ell)$ satisfies $D_k(\xx)D_\ell(\yy)\lesssim\varepsilon$, where $D_m(\ttup)=\min_{0\le i\le m}\prod_{j\ne i}|t_i-t_j|$ (see \eqref{eq:analytic}). We denote the supremum of these products over all such grids in a set $E$ by $\Capa_{k,\ell}(E)$. 

An important step in \cite[Lemma~3.8]{CCW} is to bound the length of the intersection of several parallel sections. We keep track of how far apart two points of this intersection can be. Lemma~\ref{lem:moment} quantifies this information through a distance moment. For $\dx^2\dy^3 f$ the resulting weight matches a third moment of the horizontal intersection lengths. For equal orders the two coordinate directions give reciprocal ratios of fractional integral energies. Selecting a single subset for both estimates allows the ratios to cancel.

The distance moment estimate in Lemma~\ref{lem:moment} fails already for $m=4$ (see Remark~\ref{rem:clusters}), so the argument of Section~\ref{sec:equal} does not extend directly to $\dx^4\dy^4 f$. We do not know whether the grid axiom alone yields the power $1/(2m)$, up to logarithmic losses, for $\dx^m\dy^m f$ in general. Equivalently, does there exist for each integer $m\ge1$ a finite $B_m\ge0$ such that
\[
 \Capa_{m,m}(E)\gtrsim_m p^{2m}L_p^{-B_m}
\]
for every measurable $E\subset Q$ of area $p>0$? We know of no counterexample to this assertion. Remark~\ref{rem:loss} explains why some loss relative to $p^{2m}$ is necessary.

\section{Cartesian grids and divided differences}\label{sec:grid}

For a tuple $\ttup=(t_0,\ldots,t_m)$ of distinct real numbers, put
\[
 D_m(\ttup)=\min_{0\le i\le m}\prod_{j\ne i}|t_i-t_j|, \qquad c_m(S)=\sup_{\ttup\in S^{m+1}}D_m(\ttup).
\]
In a supremum over tuples, coordinates within a tuple are always distinct. For $E\subset Q$ define
\begin{equation}\label{eq:capacity}
 \Capa_{k,\ell}(E)=\sup_{\{x_0,\ldots,x_k\}\times\{y_0,\ldots,y_\ell\}\subset E} D_k(\xx)D_\ell(\yy).
\end{equation}
An empty supremum in these definitions is zero. The containment in \eqref{eq:capacity} requires every crossing point to belong to $E$. In particular, the capacity is monotone under inclusion.

\begin{theorem}\label{thm:grid}
Let $E\subset Q$ be measurable, with $p=|E|>0$ and $L=L_p$. Then
\begin{equation}\label{eq:geom}
 \Capa_{2,2}(E)\gtrsim\frac{p^4}{L^8},\qquad \Capa_{2,3}(E)\gtrsim\frac{p^5}{L^4},\qquad \Capa_{3,3}(E)\gtrsim\frac{p^6}{L^{12}}.
\end{equation}
Transposition gives the same lower bound for $\Capa_{3,2}$ as for $\Capa_{2,3}$. The powers of $p$ cannot be decreased.
\end{theorem}

Indeed, in the strip $|x+y-1|\le r$ each section has length at most $2r$ and is an interval. Thus both coordinate sets of any grid in the strip have diameter at most $2r$, and the product in \eqref{eq:capacity} is at most $(2r)^{k+\ell}$. The area is comparable to $r$. We prove the lower bounds in Sections~\ref{sec:unequal} and~\ref{sec:equal}. We may work with a Borel subset of $E$ of the same measure, since every grid in that subset is also a grid in $E$.

\begin{proof}[Proof of Theorem~\ref{thm:main} from Theorem~\ref{thm:grid}]
For $g\in C^m(I)$ the coefficient of $t^m$ in its interpolation polynomial at $\ttup$ is
\[
 [\ttup]g=\sum_{i=0}^m \frac{g(t_i)}{\prod_{j\ne i}(t_i-t_j)}=\frac{g^{(m)}(\xi)}{m!}
\]
for some $\xi$ between the extreme nodes. The first equality is the Lagrange formula. For the second, apply Rolle's theorem $m$ times to the interpolation error.

Fix a grid in $\es$. Apply the formula in $x$ to $g(x)=[\yy]_y f(x,\cdot)$. Differentiation in $x$ commutes with this finite sum, so a second application in $y$ yields
\[
 [\xx]_x[\yy]_y f=\frac{\dx^k\dy^\ell f(\xi,\eta)}{k!\,\ell!}\ge \frac{1}{k!\,\ell!}.
\]
On the other hand, the absolute value of each summand in the double sum is at most $\varepsilon/(D_k(\xx)D_\ell(\yy))$. Hence
\begin{equation}\label{eq:analytic}
 \Capa_{k,\ell}(\es)\le k!\,\ell!\,(k+1)(\ell+1)\varepsilon .
\end{equation}
Set $p=|\es|$. In the three cases of \eqref{eq:main}, take $(m,B)=(4,8)$, $(5,4)$ and $(6,12)$, respectively. If $p\le\varepsilon$, then $p^m\le\varepsilon$. If $p>\varepsilon$, then $L_p\le L_\varepsilon$, so \eqref{eq:geom} and \eqref{eq:analytic} give $p^m\lesssim\varepsilon L_p^B\le\varepsilon L_\varepsilon^B$. In either case, $p\lesssim\varepsilon^{1/m}L_\varepsilon^{B/m}$, as required.
\end{proof}

\begin{remark}\label{rem:weak}
The bounds also hold for real $f\in L^1_{\mathrm{loc}}((0,1)^2)$ when the derivative inequality holds in distributions. It suffices to consider $\varepsilon\le1/4$. Convolve $f$ with a nonnegative smooth mollifier of integral one supported in the ball of radius $\eta$ about zero. On $Q_\eta=[2\eta,1-2\eta]^2$ the regularization $f_\eta$ satisfies the same inequality. The grid argument applies unchanged to $Q_\eta\cap\{|f_\eta|\le 2\varepsilon\}$, since the grid lies in $Q$ and the divided differences use only $Q_\eta$. Since $f_\eta\to f$ almost everywhere, almost every point of $\es$ lies in these sets for all sufficiently small $\eta$. The claim follows by Fatou's lemma.
\end{remark}

\section{A distance moment on common sections}\label{sec:moment}

\subsection{The one-dimensional estimate}
We bound a moment of pairwise distances in $S$ using $c_m(S)$ and the concentration of $S$ on intervals. We will use $s=1$ and $s=1/2$.

\begin{lemma}\label{lem:moment}
Let $m\in\{2,3\}$ and $0<s\le1$. Suppose $S\subset I$ is measurable, $c_m(S)\le d$, and for every interval $J\subset\R$ one has
\begin{equation}\label{eq:growth}
 |S\cap J|\le A |J|^s.
\end{equation}
Then
\begin{equation}\label{eq:moment}
 \iint_{S^2}|t-u|^{(m-1)s}\dd t\dd u\lesssim A d^s |S|.
\end{equation}
\end{lemma}

\begin{proof}
We may assume $|S|>0$, so $d>0$. Choose $a_1,\ldots,a_m$ in $\overline S$ maximizing the Vandermonde product $V(a_1,\ldots,a_m)=\prod_{i<j}|a_i-a_j|$. Compactness gives a maximizer, and the maximum is positive. We first show that
\begin{equation}\label{eq:fekete}
 \prod_{i=1}^m |t-a_i|\le d\qquad (t\in S).
\end{equation}
This is immediate at a node. Otherwise, for any tuple of $m+1$ distinct points, deleting the $i$th point divides its Vandermonde product by the product of the distances from that point to the others. Thus $D_m$ is the full Vandermonde product divided by the largest $m$-point subproduct. For $(a_1,\ldots,a_m,t)$ the latter is $V(a_1,\ldots,a_m)$ by maximality. The quotient equals the left side of \eqref{eq:fekete} and is bounded by $d$, since distinct points of $\overline S$ can be approximated by distinct points of $S$.

Partition $S$ into measurable sets $S_i$ by assigning every point to a nearest node $a_i$, resolving ties by the smaller index. By \eqref{eq:fekete}, $|t-a_i|\le\rho:=d^{1/m}$ on $S_i$. Fix $i,j$, and write
\[
 H=|a_i-a_j|,\qquad R=\max\{H,\rho\}.
\]
All distances between $S_i$ and $S_j$ are at most $3R$. We claim that
\begin{equation}\label{eq:small}
 \min\{|S_i|,|S_j|\}\lesssim A(d/R^{m-1})^s .
\end{equation}
If $H\le\rho$, then $R=\rho$ and each of $S_i$ and $S_j$ lies in an interval of length $2\rho$. Thus \eqref{eq:small} follows from \eqref{eq:growth}, since $d/R^{m-1}=\rho$.

Suppose now that $H>\rho$. Here we use the restriction $m\in\{2,3\}$. After interchanging $i$ and $j$ if necessary, we may assume that $|a_i-a_r|\ge H/2$ for every $r\ne i$. Indeed, if $m=2$, the only other node is $a_j$, at distance $H$ from $a_i$. If $m=3$, the triangle inequality implies that the third node is at distance at least $H/2$ from at least one of $a_i$ and $a_j$. For $t\in S_i$ and $r\ne i$,
\[
 |a_i-a_r|\le |t-a_i|+|t-a_r|\le 2|t-a_r|.
\]
Thus all factors in \eqref{eq:fekete} except $|t-a_i|$ are at least $H/4$, as illustrated in Figure~\ref{fig:cells}. It follows that $|t-a_i|\le 4^{m-1}d/H^{m-1}$, and \eqref{eq:growth} proves \eqref{eq:small}.

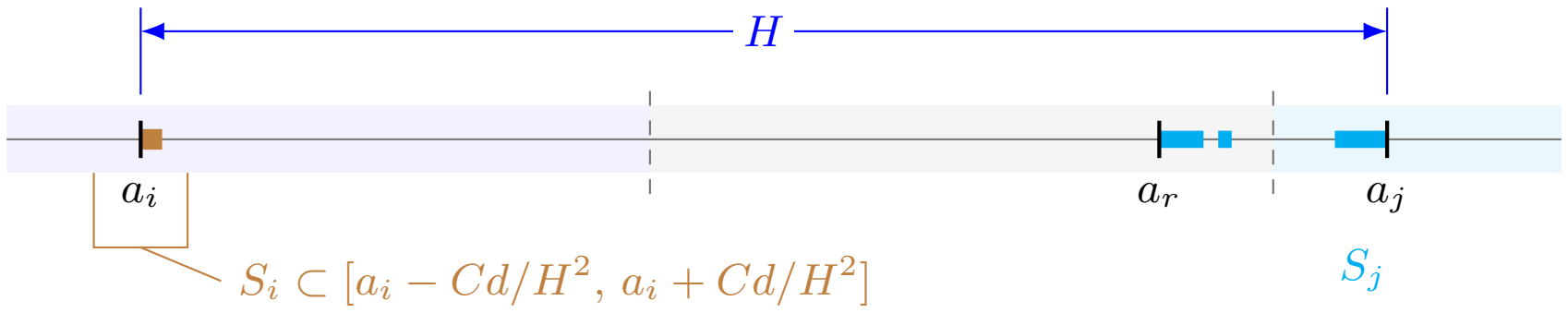
\begin{figure}[htb]
\centering
\begin{tikzpicture}[x=0.96cm,y=0.89cm,>=Latex,font=\small]
  \fill[blue!5] (0,-.27) rectangle (4.8,.27);
  \fill[black!4] (4.8,-.27) rectangle (9.45,.27);
  \fill[cyan!7] (9.45,-.27) rectangle (11.6,.27);
  \draw[black!52] (0,0)--(11.6,0);
  \foreach \x in {4.8,9.45} \draw[dashed,black!55] (\x,-.44)--(\x,.5);
  \draw[brown,line width=4.2pt,line cap=butt] (1,0)--(1.16,0);
  \draw[cyan,line width=3.5pt,line cap=butt] (8.6,0)--(8.93,0) (9.04,0)--(9.14,0) (9.91,0)--(10.3,0);
  \foreach \x/\t in {1/i,8.6/r,10.3/j}{
    \draw[black,line width=.8pt] (\x,-.15)--(\x,.15);
    \node[below] at (\x,-.21) {$a_{\t}$};}
  \draw[blue,thin] (1,.36)--(1,1.06) (10.3,.36)--(10.3,1.06);
  \draw[blue,<->] (1,.87)-- node[fill=white,inner sep=2pt] {$H$} (10.3,.87);
  \draw[brown,thin] (.65,-.27)--(.65,-.87)--(1.35,-.87)--(1.35,-.27);
  \draw[brown] (1,-.87)--(1.6,-1.14) node[right] {$S_i\subset [a_i-Cd/H^2,\,a_i+Cd/H^2]$};
  \node[cyan,below] at (10.12,-.75) {$S_j$};
\end{tikzpicture}
\caption{The case of three nodes with $H>\rho$. Dashed lines mark nearest-node boundaries. The third node $a_r$ lies nearer $a_j$, so both factors other than $|t-a_i|$ are large on $S_i$. The colored segments indicate portions of $S$.}
\label{fig:cells}
\end{figure}

Finally, the contribution from $S_i\times S_j$ is bounded by
\[
 (3R)^{(m-1)s}|S_i||S_j|\lesssim A d^s (|S_i|+|S_j|).
\]
Summing over the $m^2$ pairs proves \eqref{eq:moment}.
\end{proof}

\begin{remark}\label{rem:clusters}
Suppose $H>\rho$. The open intervals of radius $H/2$ centered at $a_i$ and $a_j$ are disjoint. When $m\le3$, at least one of these intervals contains only its center among the $m$ maximizing nodes. This is the isolation property used in the proof of \eqref{eq:small}. With four nodes, each interval may contain a pair of nearby nodes.

In fact, \eqref{eq:moment} fails for every $m\ge4$ and every $0<s\le1$. Let $S=[0,\delta]\cup[1-\delta,1]$, where $0<\delta<1/4$. Since $|S\cap J|\le\min\{|J|,2\delta\}$, condition \eqref{eq:growth} holds with $A=(2\delta)^{1-s}$. Among any $m+1$ distinct points of $S$, at least three lie in the same interval. For each of these three points, at least two factors in the product of distances to the other points are at most $\delta$, and all remaining factors are at most one. Thus $c_m(S)\le\delta^2$. Taking $d=\delta^2$ and counting pairs from opposite intervals gives
\[
 \iint_{S^2}|t-u|^{(m-1)s}\dd t\dd u\gtrsim_m\delta^2,\qquad A d^s |S|=2^{2-s}\delta^{2+s}.
\]
These estimates contradict \eqref{eq:moment} as $\delta\to0$. The same example also rules out the single-scale estimate \eqref{eq:ann} for $m\ge4$ by taking $h=1$.
\end{remark}

\subsection{Counting the same configurations in two orders}
\begin{figure}[htb]
\centering
\begin{tikzpicture}[x=1cm,y=.83cm,>=Latex,font=\small]
  \foreach \off in {0,6.55}{
    \begin{scope}[xshift=\off cm]
      \foreach \x/\i in {.42/0,1.98/1,4.03/2}{
        \draw[black!45,thin] (\x,-.13)--(\x,2.93);
        \node[below] at (\x,-.15) {$x_{\i}$};}
      \foreach \y/\t in {.75/y,2.62/z}{
        \draw[blue] (.05,\y)--(4.40,\y);
        \node[blue,left] at (.02,\y) {$\t$};
        \foreach \x in {.42,1.98,4.03} \fill[blue] (\x,\y) circle (2.35pt);}
    \end{scope}
  }
  \draw[->,black!72,semithick] (4.73,1.51)--(5.92,1.51);
  \begin{scope}[xshift=6.55cm]
    \foreach \y/\t in {.14/u,1.84/v}{
      \draw[cyan,densely dashed] (.05,\y)--(4.40,\y);
      \node[cyan,left] at (.02,\y) {$\t$};
      \foreach \x in {.42,1.98,4.03} \draw[cyan,fill=white,line width=.9pt] (\x,\y) circle (2.5pt);}
  \end{scope}
  \node at (2.22,-1.03) {$x_0,x_1,x_2\in F^y\cap F^z$};
  \node at (8.77,-1.03) {$u,y,v,z\in S_{\xx}$};
\end{tikzpicture}
\caption{Three columns shared by two rows give the six filled points. If two further heights belong to the common section, the six open points also lie in $F$. Only the marked points are required to be in the set.}
\label{fig:grid}
\end{figure}
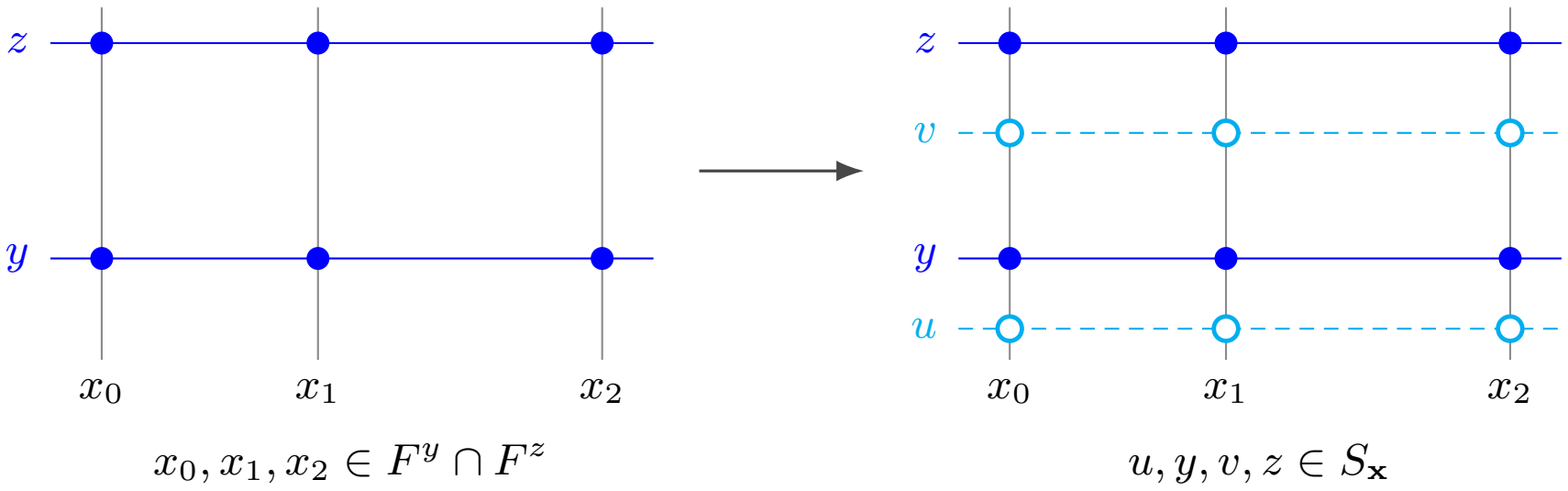

For a Borel set $F\subset E$ use the notation
\[
 F_x=\{y:(x,y)\in F\},\qquad F^y=\{x:(x,y)\in F\}.
\]
For $y,z\in I$ and $\xx=(x_0,\ldots,x_k)\in I^{k+1}$ put
\[
 b_F(y,z)=|F^y\cap F^z|,\qquad S_{\xx}=\bigcap_{i=0}^k F_{x_i}.
\]
The first quantity measures the choices for a single horizontal coordinate shared by two rows. The second set gives every row common to the chosen columns. If the $x_i$ are distinct and $\gamma=\Capa_{k,\ell}(E)$, then
\begin{equation}\label{eq:sec}
 c_\ell(S_{\xx})\le \gamma/D_k(\xx).
\end{equation}
Indeed, any $\ell+1$ distinct points of $S_{\xx}$ complete the columns to a grid contained in $F$. Figure~\ref{fig:grid} illustrates this step.

For a Borel set of tuples $\Omega\subset I^{k+1}$, define
\[
 N_\Omega(y,z)=\int_\Omega \prod_{i=0}^k\one_F(x_i,y)\one_F(x_i,z)\dd\xx .
\]
In particular, $N_{I^{k+1}}(y,z)=b_F(y,z)^{k+1}$. Suppose the vertical sections $F_x$ satisfy \eqref{eq:growth} with the same $A,s$. Every $S_{\xx}$ inherits this bound. Tonelli's theorem, Lemma~\ref{lem:moment} and \eqref{eq:sec} give, for $\ell\in\{2,3\}$,
\begin{equation}\label{eq:count}
\begin{aligned}
 &\iint_{I^2}N_\Omega(y,z)|y-z|^{(\ell-1)s}\dd y\dd z \\
 &\qquad=\int_\Omega \left(\iint_{S_{\xx}^2}|y-z|^{(\ell-1)s}\dd y\dd z\right)\dd\xx\\
 &\qquad\lesssim A\gamma^s \int_\Omega |S_{\xx}|D_k(\xx)^{-s}\dd\xx .
\end{aligned}
\end{equation}
Tuples with repeated coordinates form a null set and may be omitted from these integrals. In the last line we will use the elementary inequality
\begin{equation}\label{eq:root}
 D_k(\xx)^{-s}\le \sum_{i=0}^k\prod_{j\ne i}|x_i-x_j|^{-s}.
\end{equation}
For each summand, fixing $x_i$ and a height in $S_{\xx}$ allows us to integrate the other coordinates separately.

\section{The estimate for \texorpdfstring{$\dx^2\dy^3 f$}{the mixed derivative of orders two and three}}\label{sec:unequal}

Take $F=E$, $\gamma=\Capa_{2,3}(E)$ and $b=b_E$. We use \eqref{eq:count} with $s=1$, for which \eqref{eq:growth} holds with $A=1$. The weight $|y-z|^2$ is precisely the one that leaves an inverse first power of $|y-z|$ in H\"older's inequality below.

\begin{proof}[Proof of the middle inequality in \eqref{eq:geom}]
By Fubini and Cauchy--Schwarz,
\[
 \iint_{I^2} b(y,z)\dd y\dd z=\int_I |E_x|^2\dd x\ge p^2.
\]
Fix $c=1/12$ and put
\[
 G=\{(y,z)\in I^2:b(y,z)\ge cp^2,\ |y-z|\ge cp\}.
\]
The first restriction discards at most $cp^2$ of the integral. For the second, fix $(x,y)\in E$. The set of $z\in E_x$ with $|y-z|<cp$ has length at most $2cp$. Integrating over $E$, we lose at most $2cp^2$. Hence $\iint_G b\gtrsim p^2$. Applying H\"older's inequality to $b=(b|y-z|^{2/3})|y-z|^{-2/3}$ gives
\begin{equation}\label{eq:mixedlower}
\begin{aligned}
 p^6 &\lesssim \left(\iint_G b\right)^3\\
 &\le \left(\iint_G b(y,z)^3 |y-z|^2\dd y\dd z\right) \left(\iint_G \frac{\dd y\dd z}{|y-z|}\right)^2\\
 &\lesssim L^2\iint_G b(y,z)^3 |y-z|^2\dd y\dd z ,
\end{aligned}
\end{equation}
since the inverse distance integrates to at most $2\log(1/(cp))$ on the truncated domain.

To control the singularities in \eqref{eq:root}, set $r=cp^2/8$ and let $\Omega$ consist of triples with all pairwise distances at least $r$. For $(y,z)\in G$ the set $E^y\cap E^z$ has length $b\ge8r$. Choose $x_0,x_1,x_2$ there in turn. Excluding an interval of radius $r$ about each previously chosen point leaves
\[
 N_\Omega(y,z)\ge b(b-2r)(b-4r)\gtrsim b^3 .
\]
Using \eqref{eq:count} with $k=2$, $\ell=3$ now yields
\begin{equation}\label{eq:mixedupper}
 \iint_G b(y,z)^3|y-z|^2\dd y\dd z\lesssim \gamma\int_\Omega \frac{|S_{\xx}|}{D_2(\xx)}\dd\xx .
\end{equation}
For the summand indexed by $i$ in \eqref{eq:root}, write $|S_{\xx}|=\int_I\prod_j\one_E(x_j,y)\dd y$ and fix $(x_i,y)\in E$. Retaining only the two restrictions involving $x_i$, we obtain
\[
 \int_\Omega\frac{|S_{\xx}|}{D_2(\xx)}\dd\xx\le 3\int_E \left(\int_{\{t\in E^y:\,|x-t|\ge r\}}\frac{\dd t}{|x-t|}\right)^2 \dd x\dd y\le 3p\bigl(2\log(1/r)\bigr)^2.
\]
Since $\log(1/r)\lesssim L$, equations \eqref{eq:mixedlower} and \eqref{eq:mixedupper} give $p^6\lesssim \gamma pL^4$.
\end{proof}

\section{The estimates for \texorpdfstring{$\dx^2\dy^2 f$ and $\dx^3\dy^3 f$}{the two equal-order derivatives}}\label{sec:equal}

Here we use $s=1/2$ in \eqref{eq:count}. The kernel $|x-t|^{-1/2}$ in \eqref{eq:root} is locally integrable, so we can work with all tuples. We need a common upper bound on each family of fractional integrals in terms of its own average.

\subsection{Simultaneous control in the two directions}
For a Borel set $F\subset Q$ define
\[
 U_x^F(x,y)=\int_{F^y}\frac{\dd t}{|x-t|^{1/2}},\qquad U_y^F(x,y)=\int_{F_x}\frac{\dd t}{|y-t|^{1/2}},\qquad B_i(F)=\int_F U_i^F \quad (i=x,y).
\]
If $v=|F|$, then
\begin{equation}\label{eq:basic}
 v^2\le B_i(F)\le4v .
\end{equation}
For example, $B_y(F)\ge\int_I|F_x|^2\dd x\ge v^2$, since the kernel is at least one. Its integral over $I$ is at most four.

\begin{lemma}\label{lem:select}
There exist a Borel subset $F\subset E$ of measure $v\ge3p/4$ and positive numbers $A_x,A_y$ such that, for $i=x,y$,
\begin{equation}\label{eq:cap}
 U_i^F\le A_i\quad\text{on }F,\qquad A_i\lesssim L\,B_i(F)/v .
\end{equation}
\end{lemma}

\begin{proof}
Choose $N=\lceil 10\log_2(e/p)\rceil$. Starting with $E$, replace the current set $H$ at each step by
\[
 H'=\{(x,y)\in H: U_i^H(x,y)\le 8N B_i(H)/p\ \text{for }i=x,y\}.
\]
These sets are Borel by measurability of parameter integrals. Markov's inequality bounds the measure discarded in each direction by $p/(8N)$. Hence all sets in the first $N$ steps have measure at least $3p/4$.

Both energies $B_x(H)$ and $B_y(H)$ are nonincreasing under deletion. If at every step one of them dropped below half its preceding value, their product after $N$ steps would be at most $16p^2\,2^{-N}<(3p/4)^4$, contrary to \eqref{eq:basic}. At a step when both energies retain at least half their values, set $F=H'$ and $A_i=8N B_i(H)/p$. The potentials decrease pointwise under deletion, while $B_i(H)\le2B_i(F)$, proving both assertions.
\end{proof}

In particular, for every interval $J$ we have
\begin{equation}\label{eq:interval}
 |F_x\cap J|\le A_y |J|^{1/2},\qquad |F^y\cap J|\le A_x |J|^{1/2}.
\end{equation}
For the first bound choose any $y\in F_x\cap J$ when this intersection has positive measure. The contribution from $F_x\cap J$ to $U_y^F(x,y)$ is at least $|J|^{-1/2}|F_x\cap J|$. The argument in the other direction is identical.

\subsection{The two energy ratios}
Fix $k\in\{2,3\}$ and let $\gamma=\Capa_{k,k}(E)$. Use the set $F$ of Lemma~\ref{lem:select} throughout. Write $B_i=B_i(F)$, $b=b_F$ and
\[
 M_y=\iint_{I^2} b(y,z)^{k+1}|y-z|^{(k-1)/2}\dd y\dd z .
\]

\begin{proof}[Proof of the first and last inequalities in \eqref{eq:geom}]
By Fubini,
\[
 B_y=\iint_{I^2} b(y,z)|y-z|^{-1/2}\dd y\dd z .
\]
The contribution from $|y-z|<\delta$ is at most $4v\sqrt\delta$, by integrating in $z$ for each $(x,y)\in F$. For $\delta=v^2/64$ this is at most $B_y/2$ by \eqref{eq:basic}. On the remaining domain we factor the integrand as
\[
 b(y,z)|y-z|^{-1/2}=\bigl(b(y,z)^{k+1}|y-z|^{(k-1)/2}\bigr)^{1/(k+1)} |y-z|^{-k/(k+1)} .
\]
It follows from H\"older's inequality and $v\asymp p$ that
\begin{equation}\label{eq:equalL}
 B_y^{k+1}\lesssim M_y\left(\iint_{|y-z|\ge\delta}\frac{\dd y\dd z}{|y-z|}\right)^k\lesssim L^k M_y ,
\end{equation}
where the double integral is over $I^2$ with the indicated restriction.

To bound $M_y$ from above, use \eqref{eq:interval} and apply \eqref{eq:count} to all tuples with $\ell=k$ and $s=1/2$. Thus
\begin{equation}\label{eq:equalU}
 M_y\lesssim A_y\sqrt\gamma \int_{I^{k+1}} |S_{\xx}|D_k(\xx)^{-1/2}\dd\xx .
\end{equation}
Using \eqref{eq:root}, fixing $(x_i,y)\in F$ for each summand, and integrating the other $k$ variables independently gives
\begin{equation}\label{eq:pay}
\begin{aligned}
 \int_{I^{k+1}} |S_{\xx}|D_k(\xx)^{-1/2}\dd\xx &\le (k+1)\int_F \bigl(U_x^F(x,y)\bigr)^k\dd x\dd y\\
 &\le (k+1)A_x^{k-1}B_x .
\end{aligned}
\end{equation}
The last inequality keeps one copy of the potential inside the integral. Combining \eqref{eq:equalL}--\eqref{eq:pay} with \eqref{eq:cap} gives
\[
 B_y^{k+1}\lesssim L^k\sqrt\gamma\, A_y A_x^{k-1}B_x\lesssim L^{2k}\sqrt\gamma\,v^{-k}B_y B_x^k .
\]
Divide by $B_y B_x^k$ and then repeat the argument with the two coordinates interchanged. Since both estimates use the same $F$, we have
\[
 \sqrt\gamma\gtrsim \frac{v^k}{L^{2k}}\left(\frac{B_y}{B_x}\right)^k, \qquad \sqrt\gamma\gtrsim \frac{v^k}{L^{2k}}\left(\frac{B_x}{B_y}\right)^k .
\]
Multiplying cancels the two ratios and yields $\gamma\gtrsim p^{2k}L^{-4k}$. This completes the proof of Theorem~\ref{thm:grid}.
\end{proof}

\section{Logarithmic losses}\label{sec:compare}

We first show that a simpler argument using a single dyadic distance scale yields the same optimal powers of $\varepsilon$ as in Theorem~\ref{thm:main}, with larger logarithmic losses. We then explain why some loss is unavoidable in the equal-order grid bounds in \eqref{eq:geom}. This obstruction leaves open the possibility of removing the logarithms from \eqref{eq:main}.

\subsection{A single distance scale}
For $h=2^{-j}$, $j\ge0$, let $\Ann_h(S)$ denote the measure of the ordered pairs in $S^2$ with $h/2<|t-u|\le h$. Under the hypotheses of Lemma~\ref{lem:moment} we have
\begin{equation}\label{eq:ann}
 h^{(m-1)s}\Ann_h(S)\lesssim A d^s |S|.
\end{equation}
There is a direct proof. Divide the line into intervals of length $h/100$. Two intervals contributing a pair are separated by a distance comparable to $h$, and each has a bounded number of partners. For such a pair $J_1,J_2$ put $\mu=\min\{|S\cap J_1|,|S\cap J_2|\}$, and suppose $\mu>0$. Choose any point of $S$ in each interval. By \eqref{eq:growth}, an interval of radius $r=\tfrac12(\mu/(2A))^{1/s}$ about either point meets $S$ in measure at most $\mu/2$. Thus each $J_i$ contains a pair of points in $S$ separated by at least $r$. For $m=2$ take the pair from one interval and one point from the other. For $m=3$ take both pairs. Every node has at most one neighbor in its own interval, so $d\gtrsim h^{m-1}r$. Consequently $\mu\lesssim A d^s h^{-(m-1)s}$. Multiplying by the larger of $|S\cap J_1|$ and $|S\cap J_2|$ and summing over partners proves \eqref{eq:ann}.

\subsection{The cost of choosing a band}
The stronger estimate \eqref{eq:moment} bounds the \emph{sum} of the left sides of \eqref{eq:ann} by the same right side, up to a constant. To see what a single band gives, write $P_h=\{(y,z)\in I^2:h/2<|y-z|\le h\}$. The integral of $|y-z|^{-1}$ over $P_h$ is at most $2\log 2$. In Section~\ref{sec:unequal}, only $O(L)$ of these bands meet $G$, so some $h$ satisfies $\iint_{G\cap P_h}b\gtrsim p^2/L$. H\"older's inequality on that band and \eqref{eq:ann} in place of \eqref{eq:moment} now give
\[
 (p^2/L)^3\lesssim \Capa_{2,3}(E)\,pL^2 .
\]
In Section~\ref{sec:equal}, the truncation at $\delta$ likewise gives a band on which $\iint_{P_h} b(y,z)|y-z|^{-1/2}\dd y\dd z\gtrsim B_y/L$. Bounding all $k$ factors of $U_x^F$ in \eqref{eq:pay} pointwise gives
\[
 (B_y/L)^{k+1}\lesssim A_y\sqrt\gamma\,vA_x^k\lesssim \sqrt\gamma\,L^{k+1}v^{-k}B_y B_x^k .
\]
After transposition and multiplication in the equal-order case, the single-scale bounds are therefore
\[
 \Capa_{2,2}(E)\gtrsim p^4 L^{-12},\qquad \Capa_{2,3}(E)\gtrsim p^5 L^{-5},\qquad \Capa_{3,3}(E)\gtrsim p^6 L^{-16}.
\]
These already yield the powers of $\varepsilon$ in \eqref{eq:main} with logarithmic exponents $3$, $1$ and $8/3$, respectively. The smaller logarithmic exponents in Theorem~\ref{thm:main} result from using the full distance moment and, for equal orders, retaining one integrated potential in \eqref{eq:pay}.

\begin{remark}\label{rem:loss}
Let $M(E)=\Capa_{1,1}(E)$, the supremal area of an axis-parallel rectangle with vertices in $E$. The extreme coordinates of any grid give such a rectangle. Consequently $\Capa_{k,k}(E)\le M(E)^k$. For all sufficiently small $p$ the construction in \cite[Theorem~1]{Kovac} gives sets of area $p$ for which
\[
 \Capa_{k,k}(E)\le M(E)^k\lesssim \frac{p^{2k}}{(\log\log\log(1/p))^k}.
\]
Thus the lower bounds in \eqref{eq:geom} for equal orders must incur some loss relative to $p^{2k}$. This argument gives no obstruction to removing the logarithms in \eqref{eq:main}. The grid condition \eqref{eq:analytic} is only a necessary condition on a sublevel set.
\end{remark}

\section*{AI Statement}
\begingroup
\theoremstyle{plain}
\newtheorem*{ailemma}{Lemma}

The results of this paper, including the intermediate estimates described below, emerged from a series of exchanges between the authors and three successive OpenAI models over several months in 2026. The following chronology and the identification of the models used at each stage are based on the authors' recollection. Throughout this account, an exponent $\alpha$ refers to an upper bound of order $\varepsilon^\alpha$, up to logarithmic factors, for the area of $E=\{(x,y)\in[0,1]^2:|f(x,y)|\leq\varepsilon\}$.

On June~2, an exchange with GPT-5.5 Pro yielded the exponent $1/5$ under the hypothesis $\dx^2\dy^2 f\geq 1$. The argument counted configurations of three columns and two rows in $E$, illustrated by the six filled points in Figure~\ref{fig:grid}. For fixed $x_0<x_1<x_2$, the second divided difference $q(y)=[x_0,x_1,x_2]_x f(\cdot,y)$ satisfies $q''\geq 1/2$. At every height $y$ common to the three columns of $E$, one has $|q(y)|\leq\eta$, where $\eta=3\varepsilon/((x_1-x_0)(x_2-x_1))$. The key ingredient was the following one-dimensional lemma.

\begin{ailemma}
Let $q\in C^2([0,1])$ satisfy $q''\geq 1/2$, and let $S=\{t\in[0,1]:|q(t)|\leq\eta\}$, where $\eta>0$. If $r>0$ and $r^2\geq 32\eta$, then
\[
\bigl|\{(u,v)\in S^2:r\leq v-u<2r\}\bigr|\lesssim \frac{\eta^2}{r^2}.
\]
\end{ailemma}

Following a suggestion by the authors, GPT-5.5 Pro exploited the same convexity hypothesis more fully. All possible left endpoints of the separated pairs lie in one interval and all possible right endpoints in another, each of length at most $16\eta/r$. This observation led to the following refinement, which applies to arbitrary measurable subsets of the one-dimensional sublevel set.

\begin{ailemma}
Let $q\in C^2([0,1])$ satisfy $q''\geq 1/2$, and let $\eta,r>0$ satisfy $r^2\geq 32\eta$. For every measurable $F\subset\{t\in[0,1]:|q(t)|\leq\eta\}$,
\[
\bigl|\{(u,v)\in F^2:r\leq v-u<2r\}\bigr|\leq \frac12\bigl|\{(u,v)\in F^2:|u-v|\leq 16\eta/r\}\bigr|.
\]
\end{ailemma}

The initial argument also provided an estimate for the measure of close pairs in a vertical section of $E$, averaged over the horizontal coordinate. More precisely, writing $E_x=\{y:(x,y)\in E\}$, one obtains, for $0<\rho\leq 1$,
\[
\int_0^1\bigl|\{(u,v)\in E_x^2:|u-v|\leq\rho\}\bigr|\dd x\lesssim L_\varepsilon\bigl(\varepsilon^{1/2}+\varepsilon^{2/5}\rho^{2/5}\bigr).
\]
Combining this estimate with the preceding comparison, applied to the common vertical section of three columns, improved the exponent for $\dx^2\dy^2 f\geq 1$ to $5/24$.

At the same stage, the authors and GPT-5.5 Pro obtained the exponent $3/16$ for $\dx^2\dy^3 f\geq 1$. In this case, twice the second divided difference of $f$ in the $x$-variable has third derivative at least one in the $y$-variable. The argument used the first of the two bounds in the following lemma.

\begin{ailemma}
Let $q\in C^3([0,1])$ satisfy $q'''\geq 1$, let $\eta>0$, and let $F$ be a measurable subset of $\{t\in[0,1]:|q(t)|\leq\eta\}$. For every $0<r\leq 1$,
\[
\bigl|\{(u,v)\in F^2:r\leq v-u<2r\}\bigr|\lesssim \min\left\{\frac{\eta^{3/2}}{r^{5/2}},\frac{\eta}{r^2}|F|\right\}.
\]
\end{ailemma}

On August~1, an exchange with GPT-5.6 Pro improved the exponent for $\dx^2\dy^3 f\geq 1$ to $1/5$. The distinction between the two arguments is clearest when $\eta/r^3$ is sufficiently small. The endpoints of a separated pair then lie in distinct connected components of $\{|q|\leq\eta\}$. The June argument estimated the lengths of both components, giving the first bound in the lemma. The August argument estimated only the shorter component, whose length is $O(\eta/r^2)$, and retained the actual measure of $F$ in the other component. This gave the second bound, whose geometric counterpart is \eqref{eq:ann} with $m=3$ and $s=1$. The additional factor $|F|$ allowed the area of $E$ to be recovered upon reversing the order of integration, while the factor $r^{-2}$ canceled the dependence on the separation scale in the incidence estimate. The present formulation of this argument appears in Section~\ref{sec:unequal}.

On September~5, the authors and GPT-6 Astra obtained the exponent $1/4$ for $\dx^2\dy^2 f\geq 1$. The decisive step was to select a single subset of $E$ of comparable measure on which the fractional integrals with kernel $|t-u|^{-1/2}$ along horizontal and vertical sections are simultaneously bounded, up to a logarithmic factor, by their respective averages over that subset. This is formulated in Lemma~\ref{lem:select}. These bounds control both the concentration of the sections on short intervals, as in \eqref{eq:interval}, and the integrals of the reciprocal square roots of the products of node separations arising from divided differences, as in \eqref{eq:pay}.

On September~6, the authors and GPT-6 Astra extended this argument to $\dx^3\dy^3 f\geq 1$, obtaining the exponent $1/6$. Passing from three to four nodes in each coordinate direction changes the weight in \eqref{eq:ann} from $h^{1/2}$ to $h$ while preserving the choice $s=1/2$. In both equal-order cases, writing $k\in\{2,3\}$ for the common order of differentiation and $B_x,B_y$ for the integrals of the two fractional potentials over the selected subset, the resulting lower bounds for $\sqrt{\Capa_{k,k}(E)}$ contain the respective factors $(B_y/B_x)^k$ and $(B_x/B_y)^k$. The use of the same subset in both coordinate directions allows these factors to cancel upon multiplication, as shown in Section~\ref{sec:equal}.

During the preparation of the present manuscript, the authors revisited the earlier arguments based on the selection of a single dyadic distance scale, which are recorded in Section~\ref{sec:compare}. GPT-6 Astra then proposed choosing nodes that maximize the Vandermonde product and partitioning the one-dimensional set according to the nearest such node. The resulting polynomial bound \eqref{eq:fekete} controls the measure of the smaller of any two pieces in terms of the distance between their associated nodes, as in \eqref{eq:small}. This led to Lemma~\ref{lem:moment}, which estimates a weighted integral of pairwise distances over all scales simultaneously. A further improvement in the equal-order cases came from retaining one factor of the fractional potential inside the integral in \eqref{eq:pay}. Together, these refinements reduced the logarithmic exponents from $3$, $1$ and $8/3$ to $2$, $4/5$ and $2$, respectively, in the order of Theorem~\ref{thm:main}.

\endgroup
\section*{Acknowledgment}
RZ is supported by NSF CAREER DMS–2143989, Sloan Research Fellowship and Simons Fellowship.
\bibliographystyle{plain}
\bibliography{planar-sublevel}
\end{document}